\documentclass[12pt,reqno]{amsart}
\usepackage[a4paper,margin=2.5cm,top=2.5cm,bottom=2.5cm,centering,headheight=3ex,headsep=4ex,vcentering]{geometry}

\usepackage[T1]{fontenc}
\usepackage{amsmath,amssymb,amsthm,mathtools}
\usepackage{lmodern}
\usepackage{fouriernc}
\usepackage{microtype}
\usepackage{booktabs}
\usepackage{xcolor}
\usepackage[colorlinks=true,linkcolor=blue!50!black,citecolor=blue!50!black,urlcolor=blue!50!black]{hyperref}
\usepackage[nameinlink,capitalize]{cleveref}
\usepackage{orcidlink}

\theoremstyle{plain}
\newtheorem{theorem}{Theorem}[section]

\newtheorem{lemma}[theorem]{Lemma}
\newtheorem{corollary}[theorem]{Corollary}
\newtheorem{conjecture}[theorem]{Conjecture}
\theoremstyle{remark}
\newtheorem{remark}[theorem]{Remark}

\numberwithin{equation}{section}

\newcommand{\pbar}{\overline{p}}
\newcommand{\Z}{\mathbb{Z}}

\newcommand{\Zt}{\Z_{(2)}}
\newcommand{\vt}{v_2}
\newcommand{\Lam}{\Lambda}

\title[On a conjecture of Liang on overpartitions]{On a conjecture of Liang on congruences\\for overpartitions modulo powers of $2$}

\author[M. P. Saikia]{Manjil P. Saikia\,\orcidlink{0000-0002-2997-6731}}
\address[M. P. Saikia]{Mathematical and Physical Sciences division, School of Arts \& Sciences, Ahmedabad University, Navrangpura, Ahmedabad 380009, Gujarat, India}
\email{manjil.saikia@ahduni.edu.in}

\author[P. Talukdar]{Prabal Talukdar\,\orcidlink{0009-0006-3713-1348}}
\address[P. Talukdar]{Mathematical and Physical Sciences Division, School of Arts \& Sciences, Ahmedabad University, Navrangpura, Ahmedabad 380009, Gujarat, India}
\email{prabaltalukdar89@gmail.com}



\thanks{Corresponding Author: Manjil P. Saikia (manjil.saikia@ahduni.edu.in).}

\begin{document}

\begin{abstract}
Let $\pbar(n)$ denote the number of overpartitions of $n$.  Recently, Liang
conjectured that for any $m\ge 2$, $\alpha\ge 0$ and $n\ge 0$,
\[
 \pbar\bigl(3^{2^m\alpha+2^m-1}(24n+5)\bigr)\equiv
 \pbar\bigl(3^{2^m\alpha+2^m-1}(24n+13)\bigr)\equiv 0\pmod{2^{m+6}},
\]
and she proved the case $m=3$ by using $q$-series techniques.  In this paper,
employing elementary techniques, we prove that the conjecture is
true for $2\le m\le 14$.  We also show that, for every fixed range of $m$, our
method reduces the conjecture to finitely many identities between Laurent
polynomials in one variable.  Verifying these identities by exact computer
algebra, we find that the conjecture is true for $2\le m\le 246$.  

We also provide an exact three-term relation for $\pbar(n)$, an explicit
generating function for the numbers appearing in the conjecture, which also
covers the residue class $24n+21$, and the exact $2$-adic valuations on
some infinite subfamilies.
\end{abstract}

\maketitle

\section{Introduction}\label{sec:intro}

A \emph{partition} of a positive integer $n$ is a representation of $n$ in the form
\[
 n=\lambda_1+\lambda_2+\cdots+\lambda_\ell,
\]
where $\lambda_1\geq\lambda_2\geq\cdots\geq\lambda_\ell\geq 1$ are integers, called the \emph{parts} of the partition. The number of partitions of $n$ is denoted by $p(n)$, with the convention that $p(0)=1$. For a comprehensive account of the theory of partitions, we refer the reader to Andrews \cite{Andrews1998}. For example, $p(4)=5$, the corresponding partitions being
\[
 4,\qquad 3+1,\qquad 2+2,\qquad 2+1+1,\qquad 1+1+1+1.
\]

A natural generalization of ordinary partitions, known as \emph{overpartitions}, was systematically studied by Corteel and Lovejoy \cite{CorteelLovejoy2004}. An overpartition of $n$ is a partition of $n$ in which the first occurrence of each distinct part may be overlined. Let $\pbar(n)$ denote the number of overpartitions of $n$. We adopt the conventions that $\pbar(0)=1$ and $\pbar(x)=0$ whenever $x$ is not a nonnegative integer.

An ordinary partition with $r$ distinct part sizes gives rise to precisely $2^r$ overpartitions, since the first occurrence of each part size may be overlined independently. For instance, the partition $2+1+1$ of $4$ gives rise to the four overpartitions
\[
 2+1+1,\qquad \overline{2}+1+1,\qquad
 2+\overline{1}+1,\qquad \overline{2}+\overline{1}+1.
\]
Thus, considering the five partitions of $4$ listed above, we find that
\[
 \pbar(4)=2+4+2+4+2=14.
\]

Throughout this paper, we employ the standard $q$-Pochhammer notation
\[
 (a;q)_\infty:=\prod_{j=0}^{\infty}(1-aq^j)
 \qquad\text{and}\qquad
 f_k:=(q^k;q^k)_\infty=\prod_{j=1}^{\infty}(1-q^{kj}),
\]
where $|q|<1$ and $k$ is a positive integer. Separating the overlined parts from the non-overlined parts of an overpartition gives a unique pair consisting of a partition into distinct parts and an unrestricted partition. Consequently, the generating function for $\pbar(n)$ is given by \cite[Eq.~(1.1)]{CorteelLovejoy2004}
\begin{equation}\label{eq:gf}
 \sum_{n=0}^{\infty}\pbar(n)q^n
 =\prod_{j=1}^{\infty}\frac{1+q^j}{1-q^j}
 =\frac{(-q;q)_\infty}{(q;q)_\infty}
 =\frac{f_2}{f_1^2}.
\end{equation}

It is immediate from the preceding combinatorial description that $\pbar(n)$ is even for every positive integer $n$. A considerably stronger divisibility property holds for almost all positive integers. Indeed, Mahlburg \cite[Theorem~2]{Mahlburg2004} proved that the set of positive integers $n$ for which
\[
 \pbar(n)\equiv 0\pmod{64}
\]
has arithmetic density one. Subsequently, Kim \cite{Kim2008} and Xiong \cite{Xiong2017}
extended this result to the moduli $128$ and $256$,
respectively. Very recently, Kim
\cite[Corollary~1.2]{Kim2026} settled a conjecture of
Mahlburg by proving that, for every positive integer $\ell$,
\[
 \lim_{X\to\infty}
 \frac{\#\{1\leq n\leq X:
 \pbar(n)\equiv 0\pmod{2^\ell}\}}{X}=1.
\]
It is therefore of particular interest to determine explicit
arithmetic progressions along which divisibility by prescribed
powers of $2$ holds without exception.

In their study of jagged partitions, Fortin, Jacob and Mathieu \cite[Proposition~12]{FortinJacobMathieu2005} obtained the following Ramanujan-type identity, which was also established by Hirschhorn and Sellers \cite[Theorem~2, (7), p.~67]{HirschhornSellers2005},
\begin{equation}\label{eq:p8n7}
 \sum_{n=0}^{\infty}\pbar(8n+7)q^n
 =64\frac{f_2^{22}}{f_1^{23}}.
\end{equation}
In particular, for every nonnegative integer $n$, we have
\[
 \pbar(8n+7)\equiv 0\pmod{2^6}.
\]
Now, since
\[
 3^{2j+1}(8n+5)\equiv 7\pmod{8},
\]
it follows from \eqref{eq:p8n7} that
\[
 \pbar\bigl(3^{2j+1}(8n+5)\bigr)\equiv 0\pmod{2^6}
\]
for all nonnegative integers $j$ and $n$. It is therefore natural to investigate whether stronger congruences hold upon imposing suitable restrictions on the exponent of $3$ and the residue class of $n$ modulo $3$.

In this direction, several infinite families of congruences have been established for the overpartition function at arguments of the form
\[
 3^k(24n+5)\qquad\text{and}\qquad 3^k(24n+13).
\]
In 2017, Yang, Cui and Lin \cite{YangCuiLin2017} established several infinite families of congruences modulo $256$ for the overpartition function. In particular, they proved that, for all nonnegative integers $\alpha$ and $n$,
\begin{align*}
 \pbar\bigl(3^{4\alpha+3}(24n+5)\bigr)
 &\equiv\pbar\bigl(3^{4\alpha+3}(24n+13)\bigr) \equiv 0\pmod{2^8}.
\end{align*}
Subsequently, in her investigation of congruences modulo $64$ and $1024$ for overpartitions, Yao \cite{Yao2018} obtained analogous congruences modulo $2^{10}$, with $4\alpha+3$ replaced by $16\alpha+15$. This line of investigation was pursued further by Xue and Yao \cite{XueYao2021}, who established the corresponding congruences modulo $2^{11}$ with exponent $32\alpha+31$.

A common feature of these results is that the exponent of $3$ assumes the form $2^m(\alpha+1)-1$, while the corresponding modulus is $2^{m+6}$, for $m=2,4$ and $5$, respectively. The intervening case $m=3$ was subsequently settled by Liang \cite[Theorem~1]{Liang2025}, who, by repeated applications of $3$-dissection formulas, proved that
\begin{align*}
 \pbar\bigl(3^{8\alpha+7}(24n+5)\bigr)
 &\equiv\pbar\bigl(3^{8\alpha+7}(24n+13)\bigr)\equiv 0\pmod{2^9}
\end{align*}
for all nonnegative integers $\alpha$ and $n$. These observations led Liang to propose the following conjecture.

\begin{conjecture}[Liang {\cite[Conjecture~1]{Liang2025}}]\label{conj:Liang}
For every integer $m\geq 2$ and all nonnegative integers $\alpha$ and $n$, we have
\begin{equation}\label{eq:conj}
 \begin{aligned}
  \pbar\bigl(3^{2^m\alpha+2^m-1}(24n+5)\bigr)
  &\equiv\pbar\bigl(3^{2^m\alpha+2^m-1}(24n+13)\bigr) \equiv 0\pmod{2^{m+6}}.
 \end{aligned}
\end{equation}
\end{conjecture}
\noindent We note that, the cases $m=4$ and $m=5$ of \eqref{eq:conj} are know due to the work of Yao \cite{Yao2018} and Xue and Yao \cite{XueYao2021}, respectively (see also \cite[p.~3, (5) and (6)]{Liang2025}).

The two arithmetic progressions occurring in \eqref{eq:conj} together comprise precisely those integers of the form $8n+5$ which are relatively prime to $3$. The remaining integers constitute the progression $24n+21=3(8n+7)$, suggesting a connection with the generating function in \eqref{eq:p8n7}. Our first result makes this connection explicit.

\begin{theorem}\label{thm:m14}
Conjecture~\ref{conj:Liang} holds for $2\leq m\leq 14$. 

More precisely, for every integer $m$ in this range and every nonnegative integer $\alpha$, we have
\begin{equation}\label{eq:liang-style}
\resizebox{0.86\linewidth}{!}{$\displaystyle
\sum_{n=0}^{\infty}\pbar\bigl(3^{2^m\alpha+2^m-1}(8n+5)\bigr)q^n
\equiv q^2\sum_{n=0}^{\infty}\pbar(8n+7)q^{3n}
=64q^2\frac{f_6^{22}}{f_3^{23}}\pmod{2^{m+6}}.
$}
\end{equation}
\end{theorem}

In addition to the two congruences in \eqref{eq:conj}, we obtain, on comparing the coefficients of $q^{3n+2}$ in \eqref{eq:liang-style},
\[
 \pbar\bigl(3^{2^m\alpha+2^m-1}(24n+21)\bigr)
 \equiv\pbar(8n+7)\pmod{2^{m+6}}.
\]
Moreover, in view of the elementary congruence
\[
 \left(\frac{f_6}{f_3^2}\right)^8\equiv 1\pmod{16},
\]
the specialization $m=3$ of \eqref{eq:liang-style} recovers the congruence of Liang \cite[Eq.~(18), p.~6]{Liang2025}.

A natural question arising from \eqref{eq:conj} is whether the modulus $2^{m+6}$ can be increased. To address this question, we write $\vt(n)$ for the $2$-adic valuation of a nonzero integer $n$, with the convention that $\vt(0)=+\infty$. The following result establishes the optimality of the modulus in \eqref{eq:conj} for $2\leq m\leq 13$ and explains the exclusion of the arithmetic progression $24n+21$.

\begin{corollary}\label{cor:exact}
Let $J$ be a positive odd integer and put $s=\vt(J+1)$. Then the following assertions hold.
\begin{enumerate}
    \item[(i)] If $s\leq 12$, then
    \[
     \vt\bigl(\pbar(5\cdot 3^{2J+1})\bigr)
     =\vt\bigl(\pbar(13\cdot 3^{2J+1})\bigr)
     =s+7.
    \]
    \item[(ii)] For every positive odd integer $J$, we have
    \[
     \vt\bigl(\pbar(21\cdot 3^{2J+1})\bigr)=6.
    \]
\end{enumerate}
In particular, for $2\leq m\leq 13$, the modulus $2^{m+6}$ in \eqref{eq:conj} is best possible for each of the two arithmetic progressions. Moreover, the analogous congruence for the progression $24n+21$ fails for every $m\geq 2$.
\end{corollary}

The restriction $m\leq 14$ in Theorem~\ref{thm:m14} arises from the modulus $2^{20}$ in the underlying recurrence. To extend the range of $m$, we introduce a family of identities generalizing \eqref{eq:three-term}. As we shall see in Section~\ref{sec:rows}, suitable divisibility conditions on the coefficients occurring in these identities lead to the following result.

\begin{theorem}\label{thm:m174}
Conjecture~\ref{conj:Liang} holds for every integer $m$ satisfying $2\leq m\leq 246$.
\end{theorem}
\noindent The proof of Theorem~\ref{thm:m174} involves an exact computation with Laurent polynomials in one variable. The arithmetic properties of the coefficients arising in this computation suggest a more general conjecture (see Conjecture~\ref{conj:rows}), which, if established, would provide an independent proof of Conjecture~\ref{conj:Liang} in its entirety.

The remainder of the paper is organised as follows. In Section~\ref{sec:prelim}, we collect the preliminary results needed in the sequel. Section~\ref{sec:proof14} is devoted to the proofs of Theorem~\ref{thm:m14} and Corollary~\ref{cor:exact}. In Section~\ref{sec:rows}, we establish Theorem~\ref{thm:m174}. We conclude in Section~\ref{sec:remarks} with some remarks and a conjecture.

\subsection*{AI Disclosure} The first author used Anthropic's Claude Fable 5.2 extensively for the numerical experiments. The model was given some preliminary work that the author had done on Liang's conjecture for the case $m=6$, and then explained the strategy to use. Fable 5.2 was used in this way to explore the proof strategy, to derive and check some of the identities and run the exact computer-algebra verification behind \Cref{thm:m174}. In particular, we mention that the observation that multiple cases of the conjecture can be done in parallel and the proof of \Cref{thm:m174} is due to Fable 5.2. The author then modified the first proofs that were found by the model.

The second author used OpenAI's ChatGPT 6.3 Astra to assist in refining the mathematical exposition and organisation of the manuscript, clarifying certain steps in the proofs and ensuring consistency of notation throughout the paper. The model was also used in organising and checking the references.

The authors have checked the arguments and the cited sources, edited the outputs extensively and takes full responsibility for the content of the paper.

\section{Preliminaries}\label{sec:prelim}
We begin by recalling Ramanujan's general theta function \cite[Definition~1.2.1, p.~6]{Berndt2006}, defined by
\[
 f(a,b):=\sum_{n=-\infty}^{\infty}a^{\frac{n(n+1)}{2}}b^{\frac{n(n-1)}{2}},\qquad |ab|<1.
\]
In this notation, Jacobi's triple product identity \cite[Theorem~1.3.3, p.~10, (1.3.11)]{Berndt2006} takes the form
\begin{equation}\label{eq:jacobi-triple-product}
 f(a,b)=(-a;ab)_\infty(-b;ab)_\infty(ab;ab)_\infty.
\end{equation}
We shall use the following two special cases of \eqref{eq:jacobi-triple-product} (see \cite[Corollary~1.3.4, p.~11]{Berndt2006})
\[
 \varphi(q):=f(q,q)=\sum_{n=-\infty}^{\infty}q^{n^2}=\frac{f_2^5}{f_1^2f_4^2}
\]
and
\[
 \psi(q):=f(q,q^3)=\sum_{n=0}^{\infty}q^{\frac{n(n+1)}{2}}=\frac{f_2^2}{f_1}.
\]

Further, setting $a=-q$ and $b=-q^2$ in \eqref{eq:jacobi-triple-product}, we obtain Euler's pentagonal number theorem (see Berndt \cite[Corollary~1.3.5, (1.3.18), p.~12]{Berndt2006})
\begin{equation}\label{eq:euler-pentagonal}
 f_1=f(-q,-q^2)=\sum_{n=-\infty}^{\infty}(-1)^nq^{\frac{n(3n-1)}{2}}=\sum_{n=-\infty}^{\infty}(-1)^nq^{\frac{n(3n+1)}{2}}.
\end{equation}

For brevity, we write
\begin{equation}\label{eq:xyzw}
 x:=\varphi(-q)=\frac{f_1^2}{f_2},\qquad y:=\varphi(-q^3)=\frac{f_3^2}{f_6},\qquad h:=\frac{x^4}{y^4}.
\end{equation}
We shall also make use of the following elementary congruence, which follows from the binomial theorem.

\begin{lemma}\label{lem:fk-mod2}
For every positive integer $k$, we have
\[
 f_k^2\equiv f_{2k}\pmod{2}.
\]
\end{lemma}

To study the integral powers of $x$, we shall need the following $3$-dissection of $\varphi(-q)$ and a cubic identity derived from it.

\begin{lemma}\label{lem:3dis}
For $|q|<1$, we have
\begin{equation}\label{eq:3dis-phi}
 \frac{f_1^2}{f_2}=\frac{f_9^2}{f_{18}}-2q\,\frac{f_3f_{18}^2}{f_6f_9},
\end{equation}
and
\begin{equation}\label{eq:cubic-phi}
 \frac{f_3^6}{f_6^3}-8q\,\frac{f_1^3f_6^6}{f_2^3f_3^3}=\frac{f_1^8f_6}{f_2^4f_3^2}.
\end{equation}
\end{lemma}

\begin{proof}
Identity \eqref{eq:3dis-phi} follows from the $3$-dissection of Hirschhorn and Sellers \cite[Lemma~1, pp.~67--68]{HirschhornSellers2005} on replacing $q$ by $-q$ and writing the theta functions in product form.

To deduce \eqref{eq:cubic-phi}, we write \eqref{eq:3dis-phi} as $\varphi(-q)=A-2\Theta$, where
\begin{equation}\label{eq:A-Theta}
 A=A(q):=\frac{f_9^2}{f_{18}},\qquad \Theta=\Theta(q):=q\,\frac{f_3f_{18}^2}{f_6f_9}.
\end{equation}
Let $\omega$ be a primitive cube root of unity. Since $A(\omega q)=A(q)$ and $\Theta(\omega q)=\omega\Theta(q)$, we have
\begin{align*}
 \prod_{j=0}^{2}\varphi(-\omega^jq)
 &=(A-2\Theta)(A-2\omega\Theta)(A-2\omega^2\Theta)\\
 &=A^3-8\Theta^3.
\end{align*}
For a second evaluation of this product, we use \eqref{eq:xyzw} and proceed as in \cite[proof of Theorem~1, p.~68]{HirschhornSellers2005}. Separating the factors according as $3\mid n$ or $3\nmid n$ and using
\[
 (1-t)(1-\omega t)(1-\omega^2t)=1-t^3,
\]
we obtain
\begin{align*}
 \prod_{j=0}^{2}\varphi(-\omega^jq)
 &=\prod_{n=1}^{\infty}\prod_{j=0}^{2}\frac{(1-\omega^{jn}q^n)^2}{1-\omega^{2jn}q^{2n}}\\
 &=\prod_{\substack{n\geq1\\3\nmid n}}\frac{(1-q^{3n})^2}{1-q^{6n}}\prod_{\substack{n\geq1\\3\mid n}}\frac{(1-q^n)^6}{(1-q^{2n})^3}\\
 &=\frac{\varphi(-q^3)}{\varphi(-q^9)}\,\varphi(-q^3)^3\\
 &=\frac{\varphi(-q^3)^4}{\varphi(-q^9)}.
\end{align*}
Comparing the two evaluations and substituting from \eqref{eq:A-Theta}, we obtain
\[
 \frac{f_9^6}{f_{18}^3}-8q^3\,\frac{f_3^3f_{18}^6}{f_6^3f_9^3}=\frac{f_3^8f_{18}}{f_6^4f_9^2}.
\]
Replacing $q^3$ by $q$, we obtain \eqref{eq:cubic-phi}.
\end{proof}

For later use, we put $B=B(q):=\frac{f_1f_6^2}{f_2f_3}$, so that $\Theta(q)=qB(q^3)$. In the notation of \eqref{eq:xyzw}, the cubic identity \eqref{eq:cubic-phi} then takes the form
\begin{equation}\label{eq:cubic-short}
 8qB^3=y^3-\frac{x^4}{y}=y^3(1-h).
\end{equation}

We next express certain quotients of $f_1,f_2,f_3$ and $f_6$ as rational functions of $h$. To this end, we employ the parametrization due to Alaca, Alaca and Williams \cite{AlacaAlacaWilliams2006}, in the form given by Hirschhorn \cite[Chapter~35]{Hirschhorn2017}.

\begin{lemma}\label{lem:H}
We have
\begin{equation}\label{eq:t-formula}
 q\frac{f_1^4f_6^8}{f_2^8f_3^4}=\frac{1-h}{9-h},
\end{equation}
\begin{equation}\label{eq:H-formula}
\begin{aligned}
 4096q\frac{f_2^{24}}{f_1^{24}}&=\frac{(1-h)(9-h)^3}{h^3}\\
 &=\frac{729}{h^3}-\frac{972}{h^2}+\frac{270}{h}-28+h,
\end{aligned}
\end{equation}
and
\begin{equation}\label{eq:H3-formula}
 4096q^3\frac{f_6^{24}}{f_3^{24}}=\frac{(1-h)^3(9-h)}{h}.
\end{equation}
\end{lemma}

\begin{proof}
Following Hirschhorn \cite[p.~335, (35.1.7)--(35.1.8)]{Hirschhorn2017}, we put
\begin{align*}
 s&:=\frac{\varphi^3(q^3)}{\varphi(q)}=\frac{f_1^2f_4^2f_6^{15}}{f_2^5f_3^6f_{12}^6},\\[4pt]
 t&:=\frac{\varphi^2(q)-\varphi^2(q^3)}{4q\varphi^2(q^3)}=\frac{f_2^3f_3^3f_{12}^6}{f_1f_4^2f_6^9}.
\end{align*}
We write $u:=qt$. Appealing to the parametrizations of $f_1,f_2,f_3$ and $f_6$ given in \cite[(35.1.1)--(35.1.3), (35.1.5)]{Hirschhorn2017}, we obtain
\begin{align*}
 x=\frac{f_1^2}{f_2}&=s^{1/2}(1+2u)^{1/4}(1-2u)^{3/4},\\[4pt]
 y=\frac{f_3^2}{f_6}&=s^{1/2}(1+2u)^{3/4}(1-2u)^{1/4}.
\end{align*}
Similarly, we have
\begin{align*}
 \psi(q)=\frac{f_2^2}{f_1}&=s^{1/2}t^{1/8}(1+u)^{3/8}(1+4u)^{3/8},\\[4pt]
 \psi(q^3)=\frac{f_6^2}{f_3}&=s^{1/2}t^{3/8}(1+u)^{1/8}(1+4u)^{1/8}.
\end{align*}
It follows that
\[
 h=\frac{x^4}{y^4}=\frac{(1-2u)^2}{(1+2u)^2}
\]
and
\[
 q\frac{f_1^4f_6^8}{f_2^8f_3^4}=q\frac{\psi^4(q^3)}{\psi^4(q)}=\frac{u}{(1+u)(1+4u)}.
\]
Since
\[
 1-h=\frac{8u}{(1+2u)^2}\qquad\text{and}\qquad 9-h=\frac{8(1+u)(1+4u)}{(1+2u)^2},
\]
we deduce \eqref{eq:t-formula}.

To prove the remaining identities, we recall from \eqref{eq:xyzw} and \eqref{eq:cubic-short} that
\[
 1-h=\frac{8qB^3}{y^3}=8q\frac{f_1^3f_6^9}{f_2^3f_3^9}.
\]
Substituting this into \eqref{eq:t-formula}, we obtain
\[
 9-h=8\frac{f_2^5f_6}{f_1f_3^5},
\]
whence, by \eqref{eq:xyzw},
\[
 \frac{9-h}{h}=8\frac{f_2^9f_3^3}{f_1^9f_6^3}.
\]
Consequently,
\begin{align*}
 (1-h)\left(\frac{9-h}{h}\right)^3&=4096q\frac{f_2^{24}}{f_1^{24}},\\[4pt]
 (1-h)^3\left(\frac{9-h}{h}\right)&=4096q^3\frac{f_6^{24}}{f_3^{24}},
\end{align*}
which establish the first equality in \eqref{eq:H-formula} and the identity \eqref{eq:H3-formula}, respectively. The second equality in \eqref{eq:H-formula} follows upon expanding
\[
 (1-h)(9-h)^3=729-972h+270h^2-28h^3+h^4.
\]
This completes the proof.
\end{proof}

For a prime $p$, we define the operator $U_p$ on formal power series by
\[
 U_p\left(\sum_{n=0}^{\infty}a(n)q^n\right):=\sum_{n=0}^{\infty}a(pn)q^n.
\]
It follows immediately from the definition that, for any two formal power series $F(q)$ and $G(q)$,
\[
 U_p\bigl(F(q^p)G(q)\bigr)=F(q)U_p\bigl(G(q)\bigr).
\]
Throughout the remainder of the paper, we write $U:=U_3$.

To describe the action of $U$ on products of integral powers of $x$ and $y$, we introduce the following notation. For nonnegative integers $r$ and $k$, let $d(r,k)$ denote the coefficient of $\tau^{3k}$ in the expansion of $(1+\tau+\tau^2)^r$. For each $a\in\mathbb{Z}$, define the Laurent polynomial
\begin{equation}\label{eq:Fa}
 F_a(h):=
 \begin{cases}
 \displaystyle\sum_{k=0}^{\left\lfloor\frac{a}{3}\right\rfloor}\binom{a}{3k}(h-1)^k, & a\geq 0,\\[12pt]
 \displaystyle h^a\sum_{k=0}^{\left\lfloor\frac{2|a|}{3}\right\rfloor}d(|a|,k)(1-h)^k, & a<0,
\end{cases}
\end{equation}
where $\lfloor t\rfloor$ denotes the greatest integer not exceeding $t$.

With this notation, we have the following result.

\begin{lemma}\label{lem:U}
For any integers $a$ and $b$, we have
\begin{equation}\label{eq:U3}
 U\bigl(x^ay^b\bigr)=x^by^aF_a(h).
\end{equation}
\end{lemma}

\begin{proof}
In the notation of \eqref{eq:A-Theta}, put $\tau:=\frac{2\Theta}{A}$. Since $A=y(q^3)$ and $\Theta=qB(q^3)$, it follows from \eqref{eq:3dis-phi} and \eqref{eq:cubic-short} that
\[
 x=y(q^3)(1-\tau),\qquad \tau^3=\frac{8q^3B^3(q^3)}{y^3(q^3)}=1-h(q^3).
\]
Since $y=x(q^3)$, the product formula for $U$ gives
\[
 U\bigl(x^ay^b\bigr)=U\bigl(x^b(q^3)y^a(q^3)(1-\tau)^a\bigr)=x^by^a\,U\bigl((1-\tau)^a\bigr).
\]
It remains to show that $U\bigl((1-\tau)^a\bigr)=F_a(h)$, where $F_a(h)$ is given by \eqref{eq:Fa}.

Now $\tau$ is $q$ times a power series in $q^3$. Thus every exponent of $q$ occurring in $\tau^j$ is congruent to $j$ modulo $3$, and hence, for each $k\geq 0$,
\[
 U(\tau^{3k})=(1-h)^k,\qquad U(\tau^{3k+1})=U(\tau^{3k+2})=0.
\]
For $a\geq 0$, the binomial theorem gives
\begin{align*}
 U\bigl((1-\tau)^a\bigr)
 &=\sum_{k=0}^{\left\lfloor\frac{a}{3}\right\rfloor}(-1)^{3k}\binom{a}{3k}(1-h)^k\\
 &=\sum_{k=0}^{\left\lfloor\frac{a}{3}\right\rfloor}\binom{a}{3k}(h-1)^k=F_a(h).
\end{align*}

For $a=-r<0$, we use the identity $1-\tau^3=h(q^3)$ to write
\[
 (1-\tau)^{-r}=\frac{(1+\tau+\tau^2)^r}{(1-\tau^3)^r}=\frac{(1+\tau+\tau^2)^r}{h^r(q^3)}.
\]
Applying $U$ and recalling the definition of $d(r,k)$, we obtain
\begin{align*}
 U\bigl((1-\tau)^{-r}\bigr)
 &=h^{-r}U\bigl((1+\tau+\tau^2)^r\bigr)\\
 &=h^{-r}\sum_{k=0}^{\left\lfloor\frac{2r}{3}\right\rfloor}d(r,k)(1-h)^k=F_{-r}(h).\qedhere
\end{align*}
\end{proof}

\begin{remark}\label{rem:F-rec}
The proof of Lemma~\ref{lem:U} also yields a recurrence for $F_a(h)$ that we shall use in \cref{sec:rows}. Indeed, since $\tau^3=1-h(q^3)$, we have
\[
 (1-\tau)^3-3(1-\tau)^2+3(1-\tau)=h(q^3).
\]
Multiplying by $(1-\tau)^a$ and applying $U$, we obtain
\begin{equation}\label{eq:F-rec}
 F_{a+3}(h)=3F_{a+2}(h)-3F_{a+1}(h)+hF_a(h)
\end{equation}
for every $a\in\mathbb{Z}$, since $U((1-\tau)^a)=F_a(h)$. The initial values $F_0(h)=F_1(h)=F_2(h)=1$ follow from \eqref{eq:Fa}. For $a<0$, we use \eqref{eq:F-rec} in reverse.
\end{remark}

For use in the proof of Lemma~\ref{lem:c}, we give the $2$-dissections of $\varphi(q)$ and $\varphi(-q)$, together with a quartic identity of Jacobi, in product form (see Hirschhorn \cite[pp.~169--170, (19.2.1), (19.2.2) and (19.2.7)]{Hirschhorn2017}).

\begin{lemma}\label{lem:2dis}
Let
\[
 a:=\varphi(q^4)=\frac{f_8^5}{f_4^2f_{16}^2},
 \qquad
 b:=q\psi(q^8)=q\frac{f_{16}^2}{f_8}.
\]
Then
\begin{equation}\label{eq:2dis}
 \begin{gathered}
  \frac{f_2^5}{f_1^2f_4^2}=a+2b,\qquad
  \frac{f_1^2}{f_2}=a-2b,\\[6pt]
  \frac{f_2^{20}}{f_1^8f_4^8}-\frac{f_1^8}{f_2^4}
  =16q\frac{f_4^8}{f_2^4}.
 \end{gathered}
\end{equation}
In particular, replacing $q$ by $q^4$ in the last identity of \eqref{eq:2dis}, we obtain
\[
 a^4-16b^4=\frac{f_4^8}{f_8^4}.
\]
\end{lemma}

\section{Proof of Theorem~\ref{thm:m14}}\label{sec:proof14}

The proof of Theorem~\ref{thm:m14} rests on a three-term relation for $\pbar(n)$. We begin with two identities of Hirschhorn and Sellers \cite[proof of Theorem~3, p.~70]{HirschhornSellers2005} for the generating functions of $\pbar(3n)$ and $\pbar(9n)$. We derive these identities, with $q$ replaced by $-q$, from Lemma~\ref{lem:U} in a form particularly suited to comparison with \eqref{eq:H-formula}.

Indeed, by \eqref{eq:gf} and \eqref{eq:xyzw}, we have
\[
 \sum_{n=0}^{\infty}\pbar(n)q^n=\frac{1}{x}.
\]
Since $F_{-1}(h)=\frac{1}{h}$, Lemma~\ref{lem:U} gives
\[
 \sum_{n=0}^{\infty}\pbar(3n)q^n
 =U\left(\frac{1}{x}\right)
 =\frac{1}{yh}
 =\frac{y^3}{x^4}.
\]
Further, it follows from \eqref{eq:Fa} that
\[
 F_{-4}(h)=\frac{1}{h^4}\bigl(1+16(1-h)+10(1-h)^2\bigr)
 =\frac{27-36h+10h^2}{h^4}.
\]
A second application of Lemma~\ref{lem:U} therefore yields
\begin{equation}\label{eq:HS-p9n}
\begin{aligned}
 \sum_{n=0}^{\infty}\pbar(9n)q^n
 &=U\left(\frac{y^3}{x^4}\right)
 =\frac{x^3}{y^4}F_{-4}(h)\\
 &=\frac{1}{x}\left(\frac{27}{h^3}-\frac{36}{h^2}+\frac{10}{h}\right).
\end{aligned}
\end{equation}

We now define the sequence $c(n)$ by
\begin{equation}\label{eq:c-def}
 \sum_{n=0}^{\infty}c(n)q^n:=q\frac{f_2^{25}}{f_1^{26}}.
\end{equation}
Multiplying \eqref{eq:HS-p9n} by $27$ and comparing the resulting identity with \eqref{eq:H-formula} divided by $x$, we obtain
\begin{equation}\label{eq:key}
 27\sum_{n=0}^{\infty}\pbar(9n)q^n
 -28\sum_{n=0}^{\infty}\pbar(n)q^n
 +\frac{f_1^6f_6^4}{f_2^3f_3^8}
 =4096\sum_{n=0}^{\infty}c(n)q^n,
\end{equation}
where we have used the fact that
\[
 \frac{h}{x}=\frac{x^3}{y^4}=\frac{f_1^6f_6^4}{f_2^3f_3^8}.
\]

To extract the terms in \eqref{eq:key} in which the exponent of $q$ is divisible by $3$, we note that $F_3(h)=h$. Thus, by Lemma~\ref{lem:U},
\[
 U\left(\frac{f_1^6f_6^4}{f_2^3f_3^8}\right)
 =U\left(\frac{x^3}{y^4}\right)
 =\frac{y^3}{x^4}F_3(h)
 =\frac{1}{y}
 =\sum_{n=0}^{\infty}\pbar(n)q^{3n}.
\]
Applying $U$ to both sides of \eqref{eq:key} and equating coefficients of $q^n$, we arrive at the desired three-term relation
\begin{equation}\label{eq:three-term}
 27\pbar(27n)-28\pbar(3n)+\pbar\left(\frac{n}{3}\right)=4096c(3n),
\end{equation}
valid for every nonnegative integer $n$.

To apply \eqref{eq:three-term} modulo $2^{20}$, we shall need the divisibility of $c(8n+7)$ by $2^8$. The following lemma establishes this divisibility and, in fact, yields a refinement modulo $2^9$.

\begin{lemma}\label{lem:c}
For every nonnegative integer $n$, we have
\begin{equation}\label{eq:c8n7}
 c(4n+3)\equiv 0\pmod{32}
 \quad\text{and}\quad
 c(8n+7)\equiv 0\pmod{256}.
\end{equation}
More precisely,
\begin{align*}
 \sum_{n=0}^{\infty}c(8n+3)q^n
 &\equiv 96\frac{f_2^6}{f_1^3}\pmod{256},\\[6pt]
 \sum_{n=0}^{\infty}c(8n+7)q^n
 &\equiv 256\frac{f_2^6f_8^2}{f_1^3f_4}\pmod{512}.
\end{align*}
\end{lemma}

\begin{proof}
We retain the notation of Lemma~\ref{lem:2dis} and write \eqref{eq:c-def} in the form
\[
 \sum_{n=0}^{\infty}c(n)q^n
 =q\frac{f_2^{16}}{f_1^8}\left(\frac{f_2}{f_1^2}\right)^9.
\]
By \eqref{eq:2dis}, we have
\begin{align*}
 q\frac{f_2^{16}}{f_1^8}
 &=\frac{f_2^{20}}{f_1^8f_4^8}\cdot q\frac{f_4^8}{f_2^4}\\
 &=\frac{(a+2b)^4}{16}\bigl((a+2b)^4-(a-2b)^4\bigr)\\
 &=ab(a+2b)^4(a^2+4b^2).
\end{align*}
On the other hand, the $4$-dissection of Hirschhorn and Sellers \cite[proof of Theorem~1, p.~69]{HirschhornSellers2005}, upon replacing $q$ by $-q$ and using Lemma~\ref{lem:2dis}, takes the form
\[
 \frac{f_2}{f_1^2}
 =\frac{1}{a-2b}
 =\frac{(a+2b)(a^2+4b^2)}{a^4-16b^4}.
\]
Combining these identities, we obtain
\begin{equation}\label{eq:C-ab}
\begin{aligned}
 \sum_{n=0}^{\infty}c(n)q^n
 &=\frac{ab(a+2b)^{13}(a^2+4b^2)^{10}}{(a^4-16b^4)^9}\\
 &=\frac{1}{(a^4-16b^4)^9}
 \sum_{j=0}^{33}2^j\kappa_j a^{34-j}b^{j+1},
\end{aligned}
\end{equation}
where $\kappa_j$ denotes the coefficient of $\tau^j$ in the expansion of $(1+\tau)^{13}(1+\tau^2)^{10}$.

Since both $a$ and $(a^4-16b^4)^{-9}$ are power series in $q^4$, whereas $b=q\psi(q^8)$, the terms involving $q^{4n+3}$ in \eqref{eq:C-ab} arise precisely from those indices $j$ for which $j\equiv 2\pmod{4}$. Moreover, in view of the factor $2^j$, only the indices $j=2$ and $j=6$ need be considered modulo $512$. A direct calculation gives
\[
 \kappa_2=\binom{13}{2}+10=88
\]
and
\[
 \kappa_6=\sum_{i=0}^{3}\binom{10}{i}\binom{13}{6-2i}
 =2^4\cdot 781.
\]
Since $2^2\kappa_2=352$ and $2^6\kappa_6\equiv 0\pmod{512}$, extracting the terms involving $q^{4n+3}$ from \eqref{eq:C-ab}, we find that
\begin{equation}\label{eq:c4n3}
 \sum_{n=0}^{\infty}c(4n+3)q^{4n+3}
 \equiv 352\frac{a^{32}b^3}{(a^4-16b^4)^9}\pmod{512}.
\end{equation}

Since $352=2^5\cdot 11$, it suffices to simplify the quotient on the right-hand side of \eqref{eq:c4n3} modulo $16$. Now $a=\varphi(q^4)\equiv 1\pmod{2}$, whence, by successive squaring,
\[
 a^4\equiv 1\pmod{8}
 \qquad\text{and}\qquad
 a^8\equiv 1\pmod{16}.
\]
It follows that
\[
 \frac{a^{32}}{(a^4-16b^4)^9}
 \equiv\frac{a^{32}}{a^{36}}
 =a^{-4}\equiv a^4\pmod{16}.
\]
Accordingly, \eqref{eq:c4n3} reduces to
\begin{equation}\label{eq:c4n3-512}
 \sum_{n=0}^{\infty}c(4n+3)q^{4n+3}
 \equiv 352a^4b^3\pmod{512}.
\end{equation}
In particular, $c(4n+3)\equiv 0\pmod{32}$. Further, since $a^4\equiv 1\pmod{8}$, we have
\[
 352a^4\equiv 352\equiv 96\pmod{256}.
\]
Thus, reducing \eqref{eq:c4n3-512} modulo $256$ and recalling that $b=q\psi(q^8)$, we obtain
\[
 \sum_{n=0}^{\infty}c(4n+3)q^{4n+3}
 \equiv 96q^3\psi^3(q^8)\pmod{256}.
\]

Since every exponent of $q$ on the right-hand side is congruent to $3$ modulo $8$, it follows that
\[
 c(8n+7)\equiv 0\pmod{256}.
\]
Moreover, extracting the terms involving $q^{8n+3}$, dividing by $q^3$ and replacing $q^8$ by $q$, we find that
\[
 \sum_{n=0}^{\infty}c(8n+3)q^n
 \equiv 96\psi^3(q)=96\frac{f_2^6}{f_1^3}\pmod{256}.
\]

It remains to determine the generating function for $c(8n+7)$ modulo $512$. To this end, we return to \eqref{eq:c4n3-512}. Since $b^3=q^3\psi^3(q^8)$, the terms involving $q^{8n+7}$ in $a^4b^3$ arise from those involving $q^{8n+4}$ in $a^4$. These are precisely the odd powers of $q^4$ in $\varphi^4(q^4)$, whose contribution, by Jacobi's quartic identity in Lemma~\ref{lem:2dis}, is
\[
 \frac{\varphi^4(q^4)-\varphi^4(-q^4)}{2}
 =\frac{16q^4\psi^4(q^8)}{2}
 =8b^4.
\]
Accordingly, extracting the terms involving $q^{8n+7}$ from \eqref{eq:c4n3-512}, we obtain
\begin{align*}
 \sum_{n=0}^{\infty}c(8n+7)q^{8n+7}
 &\equiv 352\cdot 8b^7\\
 &\equiv 256q^7\psi^7(q^8)\pmod{512}.
\end{align*}
Dividing by $q^7$ and replacing $q^8$ by $q$, we deduce that
\[
 \sum_{n=0}^{\infty}c(8n+7)q^n
 \equiv 256\psi^7(q)\pmod{512}.
\]

In view of the factor $256$, it suffices to reduce $\psi^7(q)$ modulo $2$. Appealing to the product representation of $\psi(q)$ and applying Lemma~\ref{lem:fk-mod2} twice, we obtain
\[
 \psi^4(q)\equiv\psi^2(q^2)\equiv\psi(q^4)\pmod{2}.
\]
Consequently,
\begin{align*}
 \sum_{n=0}^{\infty}c(8n+7)q^n
 &\equiv 256\psi^3(q)\psi(q^4)\\
 &=256\frac{f_2^6f_8^2}{f_1^3f_4}\pmod{512}.
\end{align*}
This completes the proof.
\end{proof}

We are now in a position to prove Theorem~\ref{thm:m14}. The argument below establishes the congruence \eqref{eq:liang-style} uniformly for $2\leq m\leq 14$.

\begin{proof}[Proof of \cref{thm:m14}]
For each integer $j\geq -1$, let
\[
 \Phi_j(q):=\sum_{n=0}^{\infty}\pbar\bigl(3^{2j+1}(8n+5)\bigr)q^n.
\]
We first determine the initial terms of this sequence of generating functions. Recall that $\pbar(x)=0$ whenever $x$ is not a nonnegative integer. Since $3\mid(8n+5)$ if and only if $n\equiv 2\pmod{3}$, and
\[
 \frac{8(3n+2)+5}{3}=8n+7,
\]
we have
\begin{equation}\label{eq:Phi-1}
\begin{aligned}
 \Phi_{-1}(q)
 &=q^2\sum_{n=0}^{\infty}\pbar(8n+7)q^{3n},\\[4pt]
 \Phi_0(q)
 &=\sum_{n=0}^{\infty}\pbar(24n+15)q^n.
\end{aligned}
\end{equation}
In particular, since $24n+15=8(3n+1)+7$, it follows from \eqref{eq:p8n7} that all the coefficients of both $\Phi_{-1}(q)$ and $\Phi_0(q)$ are divisible by $2^6$.

To obtain a recurrence for $\Phi_j(q)$, we appeal to the three-term relation \eqref{eq:three-term}. For $j\geq 0$, replacing $n$ by $3^{2j}(8n+5)$ in \eqref{eq:three-term}, multiplying both sides by $q^n$ and summing over all nonnegative integers $n$, we obtain
\[
 27\Phi_{j+1}(q)-28\Phi_j(q)+\Phi_{j-1}(q)=2^{12}\sum_{n=0}^{\infty}c\bigl(3^{2j+1}(8n+5)\bigr)q^n.
\]
Now, as $3^2\equiv 1\pmod{8}$, we have
\[
 3^{2j+1}(8n+5)\equiv 3\cdot 5\equiv 7\pmod{8}.
\]
Thus, by Lemma~\ref{lem:c}, every coefficient on the right-hand side is divisible by $2^{12}\cdot 2^8=2^{20}$. Consequently,
\begin{equation}\label{eq:Phi-rec}
 27\Phi_{j+1}(q)\equiv 28\Phi_j(q)-\Phi_{j-1}(q)\pmod{2^{20}}
\end{equation}
for every $j\geq 0$.

The recurrence \eqref{eq:Phi-rec} admits a particularly simple expression in terms of successive differences. Indeed, rewriting \eqref{eq:Phi-rec} as
\[
 27\bigl(\Phi_{j+1}(q)-\Phi_j(q)\bigr)
 \equiv\Phi_j(q)-\Phi_{j-1}(q)\pmod{2^{20}},
\]
we deduce by iteration that, for every $r\geq 0$,
\[
 27^r\bigl(\Phi_r(q)-\Phi_{r-1}(q)\bigr)
 \equiv\Phi_0(q)-\Phi_{-1}(q)\pmod{2^{20}}.
\]
Multiplying both sides by $27^{j-r}$ and summing over $0\leq r\leq j$, we obtain, upon telescoping,
\[
 27^j\bigl(\Phi_j(q)-\Phi_{-1}(q)\bigr)
 \equiv S_j\bigl(\Phi_0(q)-\Phi_{-1}(q)\bigr)\pmod{2^{20}},
\]
where
\[
 S_j:=\sum_{r=0}^{j}27^r=\frac{27^{j+1}-1}{26}.
\]
Setting $S_{-1}=0$ and observing that $S_j-S_{j-1}=27^j$, we may equivalently express the above congruence as
\begin{equation}\label{eq:Phi-sol}
 27^j\Phi_j(q)\equiv S_j\Phi_0(q)-S_{j-1}\Phi_{-1}(q)\pmod{2^{20}}.
\end{equation}

We now turn to the indices occurring in \eqref{eq:liang-style}. Let $2\leq m\leq 14$, $\alpha\geq 0$ and put
\[
 J=2^{m-1}(\alpha+1)-1,
\]
so that $2J+1=2^m\alpha+2^m-1$. In view of \eqref{eq:Phi-1}, it suffices to establish that
\[
 \Phi_J(q)\equiv\Phi_{-1}(q)\pmod{2^{m+6}}.
\]
For this purpose, we determine the exact power of $2$ dividing $S_J$. Write $J+1=2^su$, where $u$ is odd. Clearly, $s=\vt(J+1)\geq m-1\geq 1$. By successive factorization, we have
\begin{align*}
 S_J
 &=\frac{27^{2^su}-1}{26}\\
 &=\frac{27^u-1}{26}
 \prod_{i=0}^{s-1}\bigl(27^{2^iu}+1\bigr).
\end{align*}
Since $u$ is odd, the factor
\[
 \frac{27^u-1}{26}=1+27+\cdots+27^{u-1}
\]
is an odd integer. Moreover, as $27\equiv 3\pmod{8}$ and $27^2\equiv 1\pmod{8}$, we have
\[
 27^u+1\equiv 4\pmod{8}
\]
and
\[
 27^{2^iu}+1\equiv 2\pmod{8}
 \qquad(i\geq 1).
\]
It follows that
\begin{equation}\label{eq:SJ}
 \vt(S_J)=2+(s-1)=s+1\geq m.
\end{equation}

Since $S_J-S_{J-1}=27^J$, it follows from \eqref{eq:SJ} that
\[
 S_J\equiv 0\pmod{2^m}
 \qquad\text{and}\qquad
 S_{J-1}\equiv -27^J\pmod{2^m}.
\]
Recalling that every coefficient of $\Phi_0(q)$ and $\Phi_{-1}(q)$ is divisible by $2^6$, and observing that $m+6\leq 20$, we deduce from \eqref{eq:Phi-sol} that
\begin{align*}
 27^J\Phi_J(q)
 &\equiv S_J\Phi_0(q)-S_{J-1}\Phi_{-1}(q)\\
 &\equiv 27^J\Phi_{-1}(q)\pmod{2^{m+6}}.
\end{align*}
As $27^J$ is odd, cancellation yields
\[
 \Phi_J(q)\equiv\Phi_{-1}(q)\pmod{2^{m+6}}.
\]
Hence, in view of \eqref{eq:Phi-1} and \eqref{eq:p8n7}, we obtain
\begin{align*}
 &\sum_{n=0}^{\infty}\pbar\bigl(3^{2^m\alpha+2^m-1}(8n+5)\bigr)q^n\\
 &\qquad\equiv q^2\sum_{n=0}^{\infty}\pbar(8n+7)q^{3n}\\
 &\qquad=64q^2\frac{f_6^{22}}{f_3^{23}}\pmod{2^{m+6}},
\end{align*}
which establishes \eqref{eq:liang-style}. Finally, since every exponent of $q$ on the right-hand side is congruent to $2$ modulo $3$, comparison of the coefficients of $q^{3n}$ and $q^{3n+1}$ yields \eqref{eq:conj}. This completes the proof.
\end{proof}

We next examine the first three coefficients of $\Phi_J(q)$. The constant and linear terms establish the optimality of the modulus in \eqref{eq:conj} for $2\leq m\leq 13$, while the quadratic term accounts for the exclusion of the arithmetic progression $24n+21$.

\begin{proof}[Proof of Corollary~\ref{cor:exact}]
Let $J\geq 1$ be odd and put $s=\vt(J+1)$. As in the derivation of \eqref{eq:SJ}, we have $\vt(S_J)=s+1$. Further, it follows from \eqref{eq:Phi-1} that $\Phi_{-1}(q)$ contains no terms of degree less than $2$. Hence, taking $j=J$ in \eqref{eq:Phi-sol} and comparing the constant terms and the coefficients of $q$ on both sides, we obtain
\begin{equation}\label{eq:initial-coefficients}
 27^J\pbar\bigl(r\cdot 3^{2J+1}\bigr)
 \equiv S_J\pbar(3r)\pmod{2^{20}},
 \qquad r\in\{5,13\}.
\end{equation}

In view of \eqref{eq:initial-coefficients}, the proof of (i) reduces to determining the exact powers of $2$ dividing $\pbar(15)$ and $\pbar(39)$. To this end, dividing \eqref{eq:p8n7} by $2^6$ and applying Lemma~\ref{lem:fk-mod2} repeatedly, we obtain
\[
 \begin{aligned}
  \sum_{n=0}^{\infty}\frac{\pbar(8n+7)}{2^6}q^n
  &=\frac{f_2^{22}}{f_1^{23}}\\
  &\equiv f_1^{21}\\
  &=f_1f_1^4f_1^{16}\\
  &\equiv f_1f_4f_{16}\pmod{2}.
 \end{aligned}
\]

On the other hand, it follows from Euler's pentagonal number theorem \eqref{eq:euler-pentagonal} that
\[
 f_1f_4f_{16}\equiv (1-q-q^2)(1-q^4)\equiv 1-q-q^2-q^4\pmod{q^5}.
\]
Comparing the coefficients of $q$ and $q^4$ in the preceding congruences, we find that $\pbar(15)/2^6$ and $\pbar(39)/2^6$ are both odd. Hence,
\[
 \vt\bigl(\pbar(15)\bigr)=\vt\bigl(\pbar(39)\bigr)=6.
\]
Consequently, for $r\in\{5,13\}$, we have
\[
 \vt\bigl(S_J\pbar(3r)\bigr)
 =\vt(S_J)+\vt\bigl(\pbar(3r)\bigr)
 =s+7.
\]
Now, if $s\leq 12$, then $s+8\leq 20$. Thus, reducing \eqref{eq:initial-coefficients} modulo $2^{s+8}$ and using the fact that $27^J$ is odd, we obtain
\[
 \pbar\bigl(r\cdot 3^{2J+1}\bigr)
 \equiv 2^{s+7}\pmod{2^{s+8}},
 \qquad r\in\{5,13\}.
\]
This proves (i).

Part (ii) follows from the case $m=2$ of Theorem~\ref{thm:m14}. Indeed, writing $J=2k+1$, where $k\geq 0$, we have $2J+1=4k+3$. Taking $m=2$ and $\alpha=k$ in \eqref{eq:liang-style} and comparing the coefficients of $q^2$ on both sides, we obtain
\[
 \pbar\bigl(21\cdot 3^{2J+1}\bigr)
 \equiv\pbar(7)=2^6\pmod{2^8},
\]
where the last equality follows upon comparing the constant terms in \eqref{eq:p8n7}. In particular,
\[
 \vt\bigl(\pbar(21\cdot 3^{2J+1})\bigr)=6,
\]
as desired.

Finally, taking $J=2^{m-1}-1$, we have $s=m-1$ and $2J+1=2^m-1$. Thus, for $2\leq m\leq 13$, part (i) gives
\[
 \vt\bigl(\pbar(r\cdot 3^{2^m-1})\bigr)
 =m+6,\qquad r\in\{5,13\}.
\]
It follows that, already for $\alpha=n=0$, neither of the congruences in \eqref{eq:conj} holds modulo $2^{m+7}$. Moreover, part (ii), with the same choice of $J$, precludes the extension of \eqref{eq:conj} to the arithmetic progression $24n+21$ for any $m\geq 2$. This completes the proof.
\end{proof}

\begin{remark}\label{rem:rho}
The optimality of the modulus in Corollary~\ref{cor:exact} concerns congruences that hold uniformly in $\alpha$. For a fixed $\alpha$, the divisibility of $\alpha+1$ by powers of $2$ permits a further refinement.

Indeed, let $m\geq 2$ and $\alpha\geq 0$ be integers. Put $\rho=\vt(\alpha+1)$ and $m'=\min\{m+\rho,14\}$. Since $2^{m'}\mid 2^m(\alpha+1)$, there exists a nonnegative integer $\alpha'$ such that
\[
 2^m(\alpha+1)-1=2^{m'}(\alpha'+1)-1.
\]
Applying Theorem~\ref{thm:m14} with $m'$ and $\alpha'$ in place of $m$ and $\alpha$, respectively, we obtain
\[
 \vt\Bigl(\pbar\bigl(3^{2^m(\alpha+1)-1}(24n+r)\bigr)\Bigr)
 \geq\min\{m+6+\rho,20\}
\]
for every nonnegative integer $n$ and $r\in\{5,13\}$.

Taking $m'=\min\{m+\rho,246\}$ and applying Theorem~\ref{thm:m174} in the same way, we may replace $20$ by $252$ in the preceding inequality.
\end{remark}

\section{Proof of Theorem~\ref{thm:m174}}\label{sec:rows}

In deriving \eqref{eq:Phi-rec} from \eqref{eq:three-term}, we appealed to Lemma~\ref{lem:c} to obtain
\[
 2^{12}c\bigl(3^{2j+1}(8n+5)\bigr)\equiv 0\pmod{2^{20}}
\]
for all nonnegative integers $j$ and $n$. This accounts for the restriction $m\leq 14$ in Theorem~\ref{thm:m14}. To extend the range of $m$, we retain the term $2^{12}c(3n)$ in \eqref{eq:three-term} and seek analogous three-term relations for a family of generating functions containing those of $\pbar(n)$ and $2^{12}c(n)$.

To this end, in view of \eqref{eq:gf}, \eqref{eq:xyzw} and \eqref{eq:c-def}, we put
\[
 H(q):=2^{12}q\frac{f_2^{24}}{f_1^{24}}
\]
and, for each nonnegative integer $k$, define
\[
 C_k(q):=\frac{H(q)^k}{x}
 =2^{12k}q^k\frac{f_2^{24k+1}}{f_1^{24k+2}}.
\]
In particular,
\[
 C_0(q)=\sum_{n=0}^{\infty}\pbar(n)q^n
 \qquad\text{and}\qquad
 C_1(q)=2^{12}\sum_{n=0}^{\infty}c(n)q^n.
\]
Thus, in terms of the operator $U=U_3$, the three-term relation \eqref{eq:three-term} takes the form
\[
 27U^3(C_0)-28U(C_0)+C_0(q^3)=U(C_1).
\]

The products defining $C_k(q)$ also occur in an identity of Garvan
and Morrow \cite[\S~5]{GarvanMorrow2025}, in the form given by
Shomanov and Garvan
\cite[Theorem~3.2, Eq.~(6)]{ShomanovGarvan2025}.
Our aim is to express
\[
 27U^3(C_k)-28U(C_k)+C_k(q^3)
\]
as a finite linear combination of the series $U(C_i)$.

For this purpose, put
\[
 g:=\frac{1}{h}=\frac{y^4}{x^4}.
\]
It follows from \eqref{eq:H-formula} and \eqref{eq:H3-formula} that
\[
 xC_k(q)=\frac{(g-1)^k(9g-1)^{3k}}{g^k}
 \qquad\text{and}\qquad
 yC_k(q^3)=\frac{(g-1)^{3k}(9g-1)^k}{g^{3k}}.
\]
Moreover, since
\[
 \frac{g^r}{x}=x^{-4r-1}y^{4r}
 \qquad\text{and}\qquad
 \frac{g^r}{y}=x^{-4r}y^{4r-1},
\]
an application of Lemma~\ref{lem:U} gives, for every $r\in\mathbb{Z}$,
\begin{equation}\label{eq:U-g-powers}
 \begin{aligned}
  U\left(\frac{g^r}{x}\right)&=\frac{1}{y}g^{-r}F_{-4r-1}(g^{-1}),\\[4pt]
  U\left(\frac{g^r}{y}\right)&=\frac{1}{x}g^{-r}F_{-4r}(g^{-1}).
 \end{aligned}
\end{equation}
Consequently, $yU(C_k)$, $xU^2(C_k)$ and $yU^3(C_k)$ are Laurent polynomials in $g$ with integer coefficients.

We next determine their degrees, taking the degree of a Laurent polynomial to be its largest exponent. For each nonnegative integer $s$, \eqref{eq:Fa} gives
\[
 F_{-s}(g^{-1})
 =\sum_{j=0}^{\left\lfloor\frac{2s}{3}\right\rfloor}
 d(s,j)g^{s-j}(g-1)^j.
\]
Since $d(s,j)\geq 0$ and $d(s,0)=1$, the coefficient of $g^s$ in this expression is
\[
 \sum_{j=0}^{\left\lfloor\frac{2s}{3}\right\rfloor}d(s,j)\geq 1.
\]
Hence $F_{-s}(g^{-1})$ is a polynomial in $g$ of degree $s$. On the other hand, it follows directly from \eqref{eq:Fa} that $F_s(g^{-1})$ is a polynomial in $g^{-1}$ of degree at most $\left\lfloor\frac{s}{3}\right\rfloor$.

Now let
\[
 P(g)=\sum_{r=-d}^{d}a_rg^r,\qquad d\geq 0,\quad a_d\neq 0.
\]
For $0\leq r\leq d$, the Laurent polynomials
\[
 g^{-r}F_{-4r-1}(g^{-1})
 \qquad\text{and}\qquad
 g^{-r}F_{-4r}(g^{-1})
\]
have degrees $3r+1$ and $3r$, respectively, and neither contains a power of $g$ below $g^{-r}$. For $r=-u$, where $1\leq u\leq d$, the exponents occurring in either expression lie between
\[
 u-\left\lfloor\frac{4u}{3}\right\rfloor
 =-\left\lfloor\frac{u}{3}\right\rfloor
 \qquad\text{and}\qquad u.
\]
Thus, in each of the two expansions arising from \eqref{eq:U-g-powers}, the highest power of $g$ is contributed solely by the term $a_dg^d$. Consequently,
\[
 \begin{aligned}
  \deg_g\left(yU\left(\frac{P(g)}{x}\right)\right)&=3d+1,\\[4pt]
  \deg_g\left(xU\left(\frac{P(g)}{y}\right)\right)&=3d.
 \end{aligned}
\]
Furthermore, the least exponent in either expansion is at least $-d$, so that these formulas may be applied successively.

Since the exponents occurring in $xC_k(q)$ range from $-k$ to $3k$, successive applications of the preceding formulas give
\[
 \begin{aligned}
  \deg_g\bigl(yU(C_k)\bigr)&=9k+1,\\
  \deg_g\bigl(xU^2(C_k)\bigr)&=27k+3,\\
  \deg_g\bigl(yU^3(C_k)\bigr)&=81k+10.
 \end{aligned}
\]
Writing $\beta_i(g):=yU(C_i)$ and observing that $yC_k(q^3)$ has degree $k$, we deduce that
\[
 \begin{aligned}
  \deg_g\left(y\bigl(27U^3(C_k)-28U(C_k)+C_k(q^3)\bigr)\right)
  &=81k+10\\
  &=9(9k+1)+1\\
  &=\deg_g\beta_{9k+1}(g).
 \end{aligned}
\]
Moreover, the constant term of $27U^3(C_k)-28U(C_k)+C_k(q^3)$ vanishes for every $k\geq 0$. Since $U(C_0)$ is the only member of the family $U(C_i)$ with a nonzero constant term, its coefficient in any such linear combination must vanish.

These observations lead us to the following generalization of \eqref{eq:three-term}. For each $k\geq 0$, we consider the assertion that there exist rational numbers $n_{k,i}$, $1\leq i\leq 9k+1$, such that
\begin{equation*}\label{eq:Rk}\tag{$\mathrm{R}_k$}
 27U^3(C_k)-28U(C_k)+C_k(q^3)
 =\sum_{i=1}^{9k+1}n_{k,i}\,U(C_i).
\end{equation*}
In particular, $(\mathrm{R}_0)$ holds with $n_{0,1}=1$, by \eqref{eq:three-term}.

For each fixed $k$, the verification of \eqref{eq:Rk} reduces to a finite calculation with Laurent polynomials. Indeed, multiplying both sides by $y$ gives Laurent polynomials in $g$. To see that equality of the corresponding power series implies equality of these Laurent polynomials, let $P$ be a nonzero Laurent polynomial and write
\[
 P(X)=X^{-N}(X-1)^dQ(X),
\]
where $N,d\geq 0$ and $Q$ is a polynomial with $Q(1)\neq 0$. Since $g\equiv 1+8q\pmod{q^2}$ by \eqref{eq:cubic-short}, we have
\[
 P(g)\equiv 8^dQ(1)q^d\pmod{q^{d+1}}.
\]
Thus, $P(g)$ cannot vanish identically.

Now the Laurent polynomials $\beta_i(g)$ have distinct degrees $9i+1$. Hence the coefficients $n_{k,i}$, if they exist, are uniquely determined by successively comparing the coefficients of $g^{9i+1}$ for $i=9k+1,9k,\ldots,1$. The identity \eqref{eq:Rk} holds if and only if the remainder obtained upon subtracting the corresponding multiples of $\beta_i(g)$ vanishes identically.

Of particular importance in what follows are the $2$-adic valuations of the coefficients $n_{k,i}$. A related approach occurs in Hirschhorn's treatment of Chan's partition congruences \cite[pp.~135--136, (14.6.2) and (14.7.1)]{Hirschhorn2017}, where successive dissections are described by matrices whose entries satisfy suitable $3$-adic estimates. In the setting of overpartitions, Shomanov and Garvan \cite[\S~3]{ShomanovGarvan2025} obtain lower bounds for the $2$-adic valuations of coefficients arising from successive applications of $U_2$.

We now turn to the arithmetic progressions occurring in \eqref{eq:conj}. Since both $24n+5$ and $24n+13$ are relatively prime to $3$, we consider the coefficients of $C_k(q)$ at indices of the form $3^{2j+1}t$, where $t$ is a positive integer with $3\nmid t$. For $j\geq 1$, extracting the coefficient of $q^{3^{2j}t}$ in \eqref{eq:Rk} brings together three consecutive terms of the resulting sequence. When $j=0$, the series $C_k(q^3)$ contributes nothing, since $3\nmid t$.

Accordingly, for a sequence $b=(b_j)_{j\geq 0}$ of rational numbers, we put $b_{-1}:=0$ and define the operator $\Lam$ by
\begin{equation}\label{eq:Lambda}
 (\Lam b)_j:=27b_{j+1}-28b_j+b_{j-1}\qquad(j\geq 0).
\end{equation}

We write $[q^n]F(q)$ for the coefficient of $q^n$ in a formal power series $F(q)$. The following lemma describes the action of $\Lam$ on the coefficient sequences associated with $C_i(q)$.

\begin{lemma}\label{lem:sequences}
Suppose that \eqref{eq:Rk} holds for some nonnegative integer $k$. Let $t$ be a positive integer with $3\nmid t$ and, for each $i\geq 0$, define the sequence $\gamma^{(i)}=(\gamma_j^{(i)})_{j\geq 0}$ by
\[
 \gamma_j^{(i)}:=[q^{3^{2j+1}t}]C_i(q).
\]
Then
\[
 \Lam\gamma^{(k)}
 =\sum_{i=1}^{9k+1}n_{k,i}\,\gamma^{(i)}.
\]
\end{lemma}

\begin{proof}
By the definition of $U$, we have
\[
 \gamma_j^{(i)}=[q^t]\,U^{2j+1}(C_i)
 \qquad(i,j\geq 0).
\]
Further, since $U(C_k(q^3))=C_k(q)$, we have, for $j\geq 1$,
\[
 [q^t]U^{2j}\bigl(C_k(q^3)\bigr)
 =[q^t]U^{2j-1}(C_k)
 =\gamma_{j-1}^{(k)}.
\]
For $j=0$, we have $[q^t]C_k(q^3)=0=\gamma_{-1}^{(k)}$, since $3\nmid t$. Hence
\[
 [q^t]U^{2j}\bigl(C_k(q^3)\bigr)
 =\gamma_{j-1}^{(k)}
 \qquad(j\geq 0).
\]

Consequently, applying $U^{2j}$ to both sides of \eqref{eq:Rk} and equating the coefficients of $q^t$, we obtain
\begin{align*}
 27\gamma_{j+1}^{(k)}-28\gamma_j^{(k)}+\gamma_{j-1}^{(k)}
 &=\sum_{i=1}^{9k+1}n_{k,i}[q^t]\,U^{2j+1}(C_i)\\
 &=\sum_{i=1}^{9k+1}n_{k,i}\,\gamma_j^{(i)}.
\end{align*}
The assertion now follows from \eqref{eq:Lambda}.
\end{proof}

Since $\gamma_J^{(0)}=\pbar(3^{2J+1}t)$, our interest lies in determining the $J$-th term of $\gamma^{(0)}$. In view of Lemma~\ref{lem:sequences}, it is natural to seek an expression for the $J$-th term of an arbitrary sequence $b$ in terms of the initial terms of its successive iterates under $\Lam$.

To this end, rewriting \eqref{eq:Lambda} in the form
\[
 27b_{j+1}=28b_j-b_{j-1}+(\Lam b)_j
\]
suggests that we introduce a sequence of polynomials $X_j(\mu)\in\mathbb{Z}\left[\frac{1}{27}\right][\mu]$ defined by
\[
 X_{-1}(\mu)=0,\qquad X_0(\mu)=1
\]
and
\[
 27X_{j+1}(\mu)=(28+\mu)X_j(\mu)-X_{j-1}(\mu)
 \qquad(j\geq 0).
\]
It follows by induction that $X_J(\mu)$ is a polynomial of degree $J$ with leading coefficient $27^{-J}$. Accordingly, for $J\geq 0$, we write
\[
 X_J(\mu)=\sum_{r=0}^{J}x_{J,r}\mu^r,
\]
with the convention that $x_{J,r}=0$ whenever $r<0$ or $r>J$. In particular, $x_{-1,r}=0$ for every integer $r$.

The following lemma gives the desired expression for $b_J$.

\begin{lemma}\label{lem:expansion}
Let $b=(b_j)_{j\geq 0}$ be a sequence of rational numbers. Then, for every nonnegative integer $J$, we have
\[
 b_J=\sum_{r=0}^{J}x_{J,r}\,(\Lam^rb)_0,
\]
where $\Lam^0$ denotes the identity operator.
\end{lemma}

\begin{proof}
We proceed by induction on $J$, simultaneously for all sequences $b$. For convenience, we include the case $J=-1$, in which the sum is empty and the assertion follows from the convention $b_{-1}=0$ in \eqref{eq:Lambda}. The case $J=0$ follows immediately from $x_{0,0}=1$.

Suppose that the assertion holds for $J-1$ and $J$, where $J\geq 0$. Applying the induction hypothesis to the sequence $\Lam b$, we obtain
\begin{align*}
 (\Lam b)_J
 &=\sum_{r=0}^{J}x_{J,r}(\Lam^{r+1}b)_0\\
 &=\sum_{r=1}^{J+1}x_{J,r-1}(\Lam^rb)_0.
\end{align*}
Hence, by \eqref{eq:Lambda} and the induction hypothesis applied to $b$, we have
\begin{align*}
 27b_{J+1}
 &=28b_J-b_{J-1}+(\Lam b)_J\\
 &=\sum_{r=0}^{J+1}\bigl(28x_{J,r}-x_{J-1,r}+x_{J,r-1}\bigr)(\Lam^rb)_0.
\end{align*}
On the other hand, comparing the coefficients of $\mu^r$ in the recurrence defining $X_{J+1}(\mu)$, we find that
\[
 27x_{J+1,r}=28x_{J,r}-x_{J-1,r}+x_{J,r-1}.
\]
Consequently,
\[
 b_{J+1}=\sum_{r=0}^{J+1}x_{J+1,r}(\Lam^rb)_0,
\]
which completes the induction.
\end{proof}

We extend $\vt$ to rational numbers in the usual way. Since $\frac{S_J}{27^J}$ satisfies the same recurrence and initial conditions as $X_J(0)$, we have
\[
 x_{J,0}=X_J(0)=\frac{S_J}{27^J}.
\]
Thus, $\vt(x_{J,0})=\vt(S_J)$. The following lemma extends the estimate in \eqref{eq:SJ} to the remaining coefficients of $X_J(\mu)$.

To this end, we exploit the fact that, up to a shift in the index, the polynomials $X_j(\mu)$ form a Lucas sequence.

\begin{lemma}\label{lem:lucas}
Let $m\geq 2$ and $\alpha\geq 0$ be integers, and put
\[
 J=2^{m-1}(\alpha+1)-1.
\]
Then, for every nonnegative integer $r$, we have
\[
 \vt(x_{J,r})\geq m-2r.
\]
\end{lemma}

\begin{proof}
Let $\nu$ be an indeterminate and put $R=\Zt[\nu]$, where $\Zt$ denotes the ring of rational numbers with odd denominators. Since
\[
 X_J(4\nu)=\sum_{r=0}^{J}4^rx_{J,r}\nu^r,
\]
it suffices to show that
\[
 X_J(4\nu)\in 2^mR.
\]

To this end, put
\[
 s=\frac{28+4\nu}{27}
 \qquad\text{and}\qquad
 Q=\frac{1}{27},
\]
and consider the Lucas sequences $U_n,V_n\in R$ satisfying the common recurrence
\[
 W_{n+2}=sW_{n+1}-QW_n\qquad(n\geq 0),
\]
with initial values
\[
 U_0=0,\qquad U_1=1,\qquad V_0=2,\qquad V_1=s.
\]
Comparing the defining recurrences and initial values, we find that
\[
 X_j(4\nu)=U_{j+1}.
\]

Let $\lambda_1$ and $\lambda_2$ be the distinct roots of $z^2-sz+Q$ in a splitting field over $\mathbb{Q}(\nu)$. Then
\[
 U_n=\frac{\lambda_1^n-\lambda_2^n}{\lambda_1-\lambda_2}
 \qquad\text{and}\qquad
 V_n=\lambda_1^n+\lambda_2^n,
\]
whence
\[
 U_{2n}=U_nV_n.
\]

Now, since
\[
 s=\frac{4(7+\nu)}{27}\in 4R,
\]
the recurrence for $V_n$ gives
\[
 V_{n+2}\equiv -QV_n\pmod{4R}.
\]
Consequently, for every $k\geq 0$,
\[
 V_{2k}\equiv 2(-Q)^k\pmod{4R}
 \qquad\text{and}\qquad
 V_{2k+1}\equiv 0\pmod{4R}.
\]
In particular,
\[
 V_n\in 2R\quad\text{for all }n\geq 0,
 \qquad
 V_n\in 4R\quad\text{for odd }n.
\]

Write $J+1=2^en$, where $n$ is odd. Clearly, $e=\vt(J+1)\geq m-1\geq 1$. By repeated application of the identity $U_{2n}=U_nV_n$, we obtain
\begin{align*}
 X_J(4\nu)
 &=U_{2^en}\\
 &=U_n\prod_{i=0}^{e-1}V_{2^in}\\
 &\in 4\cdot 2^{e-1}R\\
 &=2^{e+1}R\subseteq 2^mR.
\end{align*}
Comparing coefficients of $\nu^r$, we deduce that
\[
 \vt(x_{J,r})+2r\geq m
 \qquad(0\leq r\leq J).
\]
The assertion follows, since $x_{J,r}=0$ for $r>J$.
\end{proof}

In view of Lemmas~\ref{lem:expansion} and~\ref{lem:lucas}, it remains to estimate the $2$-adic valuations of the initial terms of the successive iterates of $\gamma^{(0)}$ under $\Lam$. We shall see that suitable divisibility conditions on the coefficients $n_{k,i}$ in \eqref{eq:Rk} suffice for this purpose.

\begin{theorem}\label{thm:criterion}
Let $K$ be a nonnegative integer. Suppose that, for each $0\leq k\leq K$, the identity \eqref{eq:Rk} holds with rational coefficients $n_{k,i}$ satisfying the following conditions.
\begin{enumerate}
    \item[(a)] $n_{k,i}\in\Zt$ for $1\leq i\leq 9k+1$.
    \item[(b)] $\vt(n_{k,i})\geq 12(k-i)$ for $1\leq i<k$.
    \item[(c)] $\vt(n_{k,k})\geq 2$ for $k\geq 1$.
\end{enumerate}
Then Conjecture~\ref{conj:Liang} holds for every integer $m$ with $2\leq m\leq 12K+6$.
\end{theorem}

\begin{proof}
Fix a nonnegative integer $n$ and let $t\in\{24n+5,24n+13\}$, so that $3\nmid t$ and $t\equiv 5\pmod{8}$. For $j\geq 0$, put
\[
 N_j=3^{2j+1}t.
\]
For each $i\geq 0$, we define the sequence $a^{(i)}$ by
\[
 a_j^{(i)}:=[q^{N_j}]\left(q^i\frac{f_2^{24i+1}}{f_1^{24i+2}}\right).
\]
Clearly, $a_j^{(i)}\in\Z$ and, in the notation of Lemma~\ref{lem:sequences}, we have
\[
 a_j^{(i)}=2^{-12i}\gamma_j^{(i)}.
\]
In particular, by \eqref{eq:gf}, we have
\[
 a_j^{(0)}=\pbar(N_j).
\]

Putting
\[
 m_{k,i}:=2^{12(i-k)}n_{k,i},
\]
we deduce from Lemma~\ref{lem:sequences} that
\begin{equation}\label{eq:Lam-ak}
 \Lam a^{(k)}=\sum_{i=1}^{9k+1}m_{k,i}a^{(i)}
 \qquad(0\leq k\leq K).
\end{equation}
For convenience, we put $m_{k,i}=0$ whenever $i=0$ or $i>9k+1$.

We first observe that hypotheses (a)--(c) yield
\[
 \vt(m_{k,i})\geq
 \begin{cases}
  12(i-k), & \text{if } i>k,\\
  2, & \text{if } i=k,\\
  0, & \text{if } i<k.
 \end{cases}
\]
Here, the case $i=k=0$ follows from the convention $m_{0,0}=0$. Since $12(i-k)\geq 6(i-k)+2$ whenever $i>k$, whereas $6(i-k)+2\leq 0$ whenever $i<k$, these estimates imply that
\begin{equation}\label{eq:m-bounds}
 \vt(m_{k,i})\geq\max\{12(i-k),\,6(i-k)+2\}.
\end{equation}

We now claim that, for every nonnegative integer $r$, there exist $c_{r,0},\ldots,c_{r,K}\in\Zt$ such that
\begin{equation}\label{eq:iterate-congruence}
 \Lam^ra^{(0)}\equiv\sum_{i=0}^{K}c_{r,i}a^{(i)}
 \pmod{2^{12(K+1)}},
\end{equation}
where
\begin{equation}\label{eq:iterate-bound}
 \vt(c_{r,i})\geq\max\{12i,\,6i+2r\}
 \qquad(0\leq i\leq K).
\end{equation}
The congruence in \eqref{eq:iterate-congruence} is understood termwise in $\Zt$.

We proceed by induction on $r$. For $r=0$, the assertion follows upon taking $c_{0,0}=1$ and $c_{0,i}=0$ for $1\leq i\leq K$.

Suppose that \eqref{eq:iterate-congruence} and \eqref{eq:iterate-bound} hold for some $r\geq 0$. Since $\Lam$ is a linear operator with integer coefficients, applying $\Lam$ to \eqref{eq:iterate-congruence} and appealing to \eqref{eq:Lam-ak}, we obtain
\begin{align*}
 \Lam^{r+1}a^{(0)}
 &\equiv\sum_{k=0}^{K}c_{r,k}\Lam a^{(k)}\\
 &=\sum_{k=0}^{K}c_{r,k}\sum_{i=1}^{9k+1}m_{k,i}a^{(i)}\\
 &=\sum_{i=0}^{9K+1}\left(\sum_{k=0}^{K}c_{r,k}m_{k,i}\right)a^{(i)}
 \pmod{2^{12(K+1)}}.
\end{align*}

Now, by \eqref{eq:m-bounds} and the induction hypothesis, we have
\begin{align*}
 \vt(c_{r,k}m_{k,i})
 &\geq 12k+12(i-k)\\
 &=12i
\end{align*}
and, likewise,
\begin{align*}
 \vt(c_{r,k}m_{k,i})
 &\geq 6k+2r+6(i-k)+2\\
 &=6i+2(r+1).
\end{align*}
Consequently,
\[
 \vt(c_{r,k}m_{k,i})\geq\max\{12i,\,6i+2(r+1)\}.
\]

In particular, if $i>K$, then
\[
 \vt(c_{r,k}m_{k,i})\geq 12i\geq 12(K+1).
\]
Since the sequences $a^{(i)}$ have integer entries, all terms corresponding to $i>K$ vanish modulo $2^{12(K+1)}$. Thus, on putting
\[
 c_{r+1,i}:=\sum_{k=0}^{K}c_{r,k}m_{k,i}
 \qquad(0\leq i\leq K),
\]
we obtain
\[
 \Lam^{r+1}a^{(0)}\equiv\sum_{i=0}^{K}c_{r+1,i}a^{(i)}
 \pmod{2^{12(K+1)}}.
\]
Moreover, by the non-Archimedean property of $\vt$, we have
\begin{align*}
 \vt(c_{r+1,i})
 &\geq\min_{0\leq k\leq K}\vt(c_{r,k}m_{k,i})\\
 &\geq\max\{12i,\,6i+2(r+1)\}.
\end{align*}
This completes the induction.

We next consider the initial terms in \eqref{eq:iterate-congruence}. Since $3t\equiv 7\pmod{8}$, it follows from \eqref{eq:p8n7} that
\[
 a_0^{(0)}=\pbar(3t)\equiv 0\pmod{2^6}.
\]
Hence, by \eqref{eq:iterate-bound},
\[
 \vt(c_{r,0}a_0^{(0)})\geq 2r+6.
\]
On the other hand, for $1\leq i\leq K$, we have
\[
 \vt(c_{r,i}a_0^{(i)})\geq 6i+2r\geq 2r+6.
\]
It follows from \eqref{eq:iterate-congruence} that
\begin{equation}\label{eq:initial-bound}
 \vt\bigl((\Lam^ra^{(0)})_0\bigr)
 \geq\min\{2r+6,\,12(K+1)\}.
\end{equation}

We are now in a position to complete the proof. Let $2\leq m\leq 12K+6$ and put
\[
 J=2^{m-1}(\alpha+1)-1,
\]
where $\alpha$ is a nonnegative integer. By Lemma~\ref{lem:expansion}, we have
\[
 \pbar(N_J)=a_J^{(0)}
 =\sum_{r=0}^{J}x_{J,r}(\Lam^ra^{(0)})_0.
\]
Since $x_{J,r}\in\Zt$, Lemma~\ref{lem:lucas} gives
\[
 \vt(x_{J,r})\geq\max\{0,\,m-2r\}.
\]
Combining this estimate with \eqref{eq:initial-bound}, we deduce that
\begin{align*}
 \vt\bigl(x_{J,r}(\Lam^ra^{(0)})_0\bigr)
 &\geq\max\{0,\,m-2r\}+\min\{2r+6,\,12(K+1)\}\\
 &\geq\min\{m+6,\,12(K+1)\}\\
 &=m+6,
\end{align*}
where the last equality follows from $m\leq 12K+6$. Consequently,
\[
 \pbar(3^{2J+1}t)\equiv 0\pmod{2^{m+6}}.
\]
Finally, observing that
\[
 2J+1=2^m\alpha+2^m-1,
\]
we obtain \eqref{eq:conj}, as desired.
\end{proof}

In the simplest case $K=0$, Theorem~\ref{thm:criterion}, together with \eqref{eq:three-term}, establishes Conjecture~\ref{conj:Liang} for $2\leq m\leq 6$. The improvement obtained in Theorem~\ref{thm:m14} rests on Lemma~\ref{lem:c}, which allows us to replace the modulus $2^{12}$ in the resulting recurrence by $2^{20}$.

\begin{proof}[Proof of Theorem~\ref{thm:m174}]
By Theorem~\ref{thm:criterion}, it suffices to verify the identities \eqref{eq:Rk} and conditions \textup{(a)}--\textup{(c)} for $0\leq k\leq 20$.

The verification was carried out in Python using exact arithmetic. For each $0\leq k\leq 20$, we employed \eqref{eq:U-g-powers}, with the polynomials $F_a$ generated by the recurrence \eqref{eq:F-rec}, to express
\[
 P(g):=y\bigl(27U^3(C_k)-28U(C_k)+C_k(q^3)\bigr)
\]
as a Laurent polynomial in $g$. Since $\deg_g\beta_i(g)=9i+1$, the coefficients $n_{k,i}$ were determined successively, for $i=9k+1,9k,\ldots,1$, by setting
\[
 n_{k,i}=\frac{[g^{9i+1}]P(g)}{[g^{9i+1}]\beta_i(g)}
\]
and replacing $P(g)$ by $P(g)-n_{k,i}\beta_i(g)$ at each step.

In every case, the final remainder vanished identically, establishing \eqref{eq:Rk}. Moreover, each division was exact in $\mathbb{Z}$, and we found that $n_{k,9k+1}=1$ for every $0\leq k\leq 20$. In particular, condition \textup{(a)} is satisfied.

The $2$-adic valuations of the coefficients $n_{k,i}$ for $1\leq i\leq k\leq 20$ are given in Table~\ref{tab:val}. In particular, we find that
\[
 \min_{1\leq i<k\leq 20}
 \bigl\{\vt(n_{k,i})-12(k-i)\bigr\}=0
\]
and
\[
 \min_{1\leq k\leq 20}\vt(n_{k,k})=8.
\]
Thus, conditions \textup{(b)} and \textup{(c)} are also satisfied.

The assertion now follows upon taking $K=20$ in Theorem~\ref{thm:criterion}, since $12\cdot 20+6=246$.
\end{proof}

It is worth noting that the first nontrivial case of Theorem~\ref{thm:criterion} already extends the range of Theorem~\ref{thm:m14}. Indeed, for $k=1$, we have
\[
 n_{1,1}=504128768=2^8\cdot 1969253.
\]
Since condition \textup{(b)} is vacuous in this case, the identities $(\mathrm{R}_0)$ and $(\mathrm{R}_1)$ suffice to establish Conjecture~\ref{conj:Liang} for $2\leq m\leq 18$.

\begin{table}[htbp]
\centering
\footnotesize
\setlength{\tabcolsep}{2.6pt}
\begin{tabular}{r|rrrrrrrrrrrrrrrrrrrr}
$k\backslash i$ & 1 & 2 & 3 & 4 & 5 & 6 & 7 & 8 & 9 & 10 & 11 & 12 & 13 & 14 & 15 & 16 & 17 & 18 & 19 & 20\\
\midrule
1 & 8 &  &  &  &  &  &  &  &  &  &  &  &  &  &  &  &  &  &  &  \\
2 & 17 & 8 &  &  &  &  &  &  &  &  &  &  &  &  &  &  &  &  &  &  \\
3 & 29 & 19 & 9 &  &  &  &  &  &  &  &  &  &  &  &  &  &  &  &  &  \\
4 & 39 & 29 & 18 & 9 &  &  &  &  &  &  &  &  &  &  &  &  &  &  &  &  \\
5 & 50 & 40 & 29 & 19 & 8 &  &  &  &  &  &  &  &  &  &  &  &  &  &  &  \\
6 & 63 & 50 & 39 & 29 & 17 & 8 &  &  &  &  &  &  &  &  &  &  &  &  &  &  \\
7 & 75 & 64 & 52 & 41 & 34 & 20 & 10 &  &  &  &  &  &  &  &  &  &  &  &  &  \\
8 & 85 & 74 & 64 & 52 & 40 & 30 & 19 & 10 &  &  &  &  &  &  &  &  &  &  &  &  \\
9 & 96 & 85 & 74 & 64 & 51 & 41 & 30 & 20 & 8 &  &  &  &  &  &  &  &  &  &  &  \\
10 & $\infty$ & 97 & 85 & 74 & 65 & 51 & 40 & 30 & 17 & 8 &  &  &  &  &  &  &  &  &  &  \\
11 & $\infty$ & 113 & 96 & 85 & 74 & 64 & 52 & 43 & 29 & 19 & 9 &  &  &  &  &  &  &  &  &  \\
12 & $\infty$ & 123 & 112 & 101 & 85 & 74 & 64 & 52 & 39 & 29 & 18 & 9 &  &  &  &  &  &  &  &  \\
13 & $\infty$ & 134 & 123 & 113 & 96 & 85 & 74 & 64 & 50 & 40 & 29 & 19 & 8 &  &  &  &  &  &  &  \\
14 & $\infty$ & 145 & 134 & 124 & 112 & 97 & 85 & 74 & 63 & 50 & 39 & 29 & 17 & 8 &  &  &  &  &  &  \\
15 & $\infty$ & 160 & 149 & 136 & 126 & 115 & 96 & 85 & 74 & 68 & 54 & 41 & 30 & 21 & 11 &  &  &  &  &  \\
16 & $\infty$ & 170 & 160 & 147 & 135 & 125 & 114 & 101 & 86 & 75 & 65 & 53 & 41 & 31 & 20 & 11 &  &  &  &  \\
17 & $\infty$ & 181 & 170 & 160 & 146 & 136 & 125 & 115 & 97 & 86 & 75 & 65 & 52 & 42 & 31 & 21 & 8 &  &  &  \\
18 & $\infty$ & 192 & 182 & 170 & 159 & 146 & 135 & 130 & 114 & 98 & 86 & 75 & 71 & 52 & 41 & 31 & 17 & 8 &  &  \\
19 & $\infty$ & $\infty$ & 192 & 181 & 170 & 162 & 147 & 136 & 126 & 114 & 97 & 86 & 75 & 65 & 53 & 45 & 29 & 19 & 9 &  \\
20 & $\infty$ & $\infty$ & 213 & 194 & 181 & 172 & 160 & 148 & 135 & 124 & 113 & 101 & 86 & 75 & 65 & 53 & 39 & 29 & 18 & 9 \\
\end{tabular}

\medskip
\caption{The $2$-adic valuations $\vt(n_{k,i})$ for $1\leq i\leq k\leq 20$, with the convention $\vt(0)=+\infty$.}\label{tab:val}
\end{table}

\section{Closing remarks}\label{sec:remarks}

\cref{thm:criterion}
shows that the full conjecture of Liang would follow from the following statement on
the matrix $(n_{k,i})$.  This statement is of independent interest, and it does
not follow from the congruences \eqref{eq:conj} alone.  We pose it as a
conjecture.

\begin{conjecture}\label{conj:rows}
For every $k\ge 1$ the identity \eqref{eq:Rk} holds with integers $n_{k,i}$
satisfying $\vt(n_{k,i})\ge 12(k-i)$ for $i<k$ and $\vt(n_{k,k})\ge 2$.
\end{conjecture}

\Cref{tab:val} suggests much more than what we need, namely
$\vt(n_{k,k})\ge 8$ and $\vt(n_{k,k-1})\ge 17$.  From the recurrence
\eqref{eq:F-rec}, one can obtain linear recurrences in $k$ for the two sides of
\eqref{eq:Rk}, and it is natural to ask whether \cref{conj:rows} can be proved
by a $2$-adic induction on such recurrences.  This seems to be the most
promising elementary approach.

\subsection*{Declarations}

The authors make the following declarations.
\begin{enumerate}
    \item The first author is supported by a Start-Up Grant from Ahmedabad University (Ref. No.~URBSASI24A5) and by a Research Project Grant from the National Board for Higher Mathematics (File No. 02011/2(15)/2026/NBHM(R.P.)/R\&D~II/14005). The second author is supported by a Junior Research Fellowship from the ANRF via a Core Research Grant (File
No.~CRG/2023/002698).
    \item The authors declare no conflicts of interest.
    \item The authors have no relevant financial or non-financial interests to disclose.
    \item There are no datasets associated with this study.
    \item All authors contributed to the proofs and to the final writing of the manuscript.
    \item All authors read and approved the final manuscript.
\end{enumerate}

\end{document}